\documentclass[10pt,leqno]{amsart}
\usepackage[T1]{fontenc}
\usepackage{lmodern,amssymb,mathtools,microtype}
\usepackage{tikz}
\usetikzlibrary{arrows.meta}
\usepackage[paperwidth=7in,paperheight=10in,textwidth=30pc,
  textheight=584pt,hcentering,top=73.6pt,headheight=8pt,headsep=14pt]{geometry}
\usepackage[hidelinks,pdfauthor={Xuanheng Zhao},
  pdftitle={Order-types of uncountable models of Peano arithmetic},
  pdfkeywords={Peano arithmetic, nonstandard models, order-types,
    standard systems, cofinal elementary extensions, order-embeddings}]{hyperref}
\newcommand{\doilink}[1]{\href{https://doi.org/#1}{doi:\nolinkurl{#1}}}
\theoremstyle{plain}
\newtheorem{theorem}{Theorem}[section]
\newtheorem{lemma}[theorem]{Lemma}
\newtheorem{proposition}[theorem]{Proposition}
\newtheorem{corollary}[theorem]{Corollary}
\theoremstyle{definition}
\newtheorem*{definition}{Definition}
\newtheorem*{question}{Question}

\DeclareMathAlphabet{\theory}{OT1}{cmss}{m}{n}
\newcommand{\PA}{\theory{PA}}
\newcommand{\ZFC}{\theory{ZFC}}
\newcommand{\LA}{\mathcal{L}_{A}}
\newcommand{\N}{\mathbb N}
\newcommand{\Rep}{\operatorname{Rep}}
\newcommand{\SSy}{\operatorname{SSy}}
\newcommand{\Th}{\operatorname{Th}}
\newcommand{\card}{\operatorname{card}}
\newcommand{\cfext}{\subseteq_{\rm cf}}
\newcommand{\ord}[1]{#1\mathord{\upharpoonright}_{<}}
\newcommand{\con}{\mathfrak c}
\newcommand{\tup}[1]{\bar b_{#1}}

\newcommand{\nameditem}[2]{%
  \renewcommand{\theenumi}{#1}\item\label{#2}}

\allowdisplaybreaks

\title[Order-types of uncountable models of arithmetic]
  {Order-types of uncountable models\\ of Peano arithmetic}
\author{Xuanheng Zhao}
\address{School of Mathematics, Nanjing University, Nanjing, Jiangsu 210093,
  People's Republic of China}
\email{xuanheng21@gmail.com}

\begin{document}
\begin{abstract}
There is a model of $\PA$ whose order is
not isomorphic to that of any model of true arithmetic.
\end{abstract}
\maketitle
\tableofcontents

\section{Introduction}

Friedman~\cite[Problem~14]{F} asked whether, for every
consistent extension $T$ of $\PA$, the nonstandard models of $T$
have precisely the same order-types as the nonstandard models of
$\PA$. The countable case follows from Henkin's observation
\cite{H} that every countable nonstandard model of $\PA$
has order-type $\N+\mathbb Z\cdot\mathbb Q$.

In general, every nonstandard model of $\PA$ has order-type
$\N+\mathbb Z\cdot D$ for some dense linear order $D$ without
endpoints \cite[Theorem~6.4]{K}.
Potthoff~\cite{P} proved that no model of $\PA$ has order-type
$\N+\mathbb Z\cdot\mathbb R$.

Following Bovykin and Kaye~\cite{BK}, let $\mathcal C_T$ be the class
of order-types of uncountable models of a completion $T$ of $\PA$.
Since every consistent extension of $\PA$ has a completion, the
question is whether $\mathcal C_T$ is independent of $T$.
In the formulation of Kossak and Schmerl~\cite[Question~14]{KS},
given an uncountable $M\models\PA$ and a completion $T$ of $\PA$,
can the order of $M$ be expanded to a model of $T$? For related
questions about fragments of $\PA$ see Galeotti and L\"owe~\cite{GL}.

We give a negative answer in $\ZFC$. We construct a model whose order
cannot be expanded to a model of true arithmetic. Bovykin and
Kaye~\cite{BK} suggest that $\mathcal C_T$ might be the same for
all $T\ne\Th(\N)$. Even among these $T$ there are $2^{\aleph_0}$
pairwise incomparable classes $\mathcal C_T$
(Corollary~\ref{incomparable}).

We shall give a condition on two initial intervals of a model
which ensures that its order determines its standard system (Lemma~\ref{transfer}).
The following theorem allows us to impose this condition while
preserving a given standard system.

We follow Kaye~\cite{K} in our notation. Write $\ord M$ for the
order reduct of $M$, $[0,a)^M$ for the ordered interval below $a$,
and $a>\N$ if $a$ is nonstandard. All embeddings of intervals are
order-embeddings. We write $A\cfext M$ if $M$ is a cofinal extension
of $A$. Put $\con=2^{\aleph_0}$.

Recall that $c$ codes $S\subseteq\N$ in $M$ if
$S=\{i\in\N : M\models(c)_i\ne0\}$, where $(c)_i$ denotes the
$i$th term of the sequence coded by $c$. The family of all such sets
is $\SSy(M)$. If $M$ is nonstandard, then these are just the sets
$\{i\in\N : M\models\theta(i,\bar b)\}$
where $\theta$ is a formula of the language of arithmetic and
$\bar b\in M$.

\begin{theorem}\label{main}
Let $A\models\PA$ be countable and let $a>\N$ in $A$. There is an
elementary extension $M$ of $A$ such that
\begin{enumerate}
\nameditem{CF}{main:cf} $A\cfext M$ and $\card(M)=\con$,
\nameditem{SSy}{main:ssy} $\SSy(M)=\SSy(A)$,
\nameditem{NE}{main:noembedding} there is no order-embedding of $[0,a^2)^M$ in $[0,a)^M$.
\end{enumerate}
\end{theorem}

\begin{corollary}\label{fried}
There is a nonstandard $M\models\PA$ such that
$\ord M\not\cong\ord N$ for every $N\models\Th(\N)$.
\end{corollary}

Assuming $\diamondsuit_{\aleph_1}$, Shelah~\cite[Theorem~4.6]{Sh}
constructed, for each countable model of $\PA$, an elementary
extension $M$ of power $\aleph_1$ in which $E^5_M=E^3_M$. In other
words, for all $u,v>\N$ in $M$ the intervals below $u$ and $v$ are
isomorphic if and only if there is a $c\in M$ such that
\[
 u<cv,\qquad v<cu,\qquad c^n<\min\{u,v\}\quad(n\in\N).
\]
For $u=a$ and $v=a^2$ this would give both $a<c$ and $c<a$.
Theorem~\ref{main} deals with just this pair. It rules out even
an embedding of the longer interval in the shorter one.

We now derive Corollaries~\ref{fried} and~\ref{incomparable}
from Theorem~\ref{main}. Section~\ref{outline} gives an outline
of the proof of the theorem.

The proof of the following lemma is inspired by Shelah \cite{Sh}. We compare
rational powers of $a$ computed in two models with the same order.
Condition~\eqref{main:noembedding} of Theorem~\ref{main} gives enough
information about their relative positions
to recover, in either model, the digits of a real coded in the other.

\begin{lemma}\label{transfer}
Suppose $M,N\models\PA$, $\ord M\cong\ord N$, and for some $a>\N$
in $M$ there is no order-embedding of $[0,a^2)^M$ in $[0,a)^M$.
Then $\SSy(M)=\SSy(N)$.
\end{lemma}

\begin{proof}
Identify the two orderings by an isomorphism. For each $x$ write $[x]$ for
the equivalence class of $[0,x)$ under mutual embeddability, and put
$[x]\le [y]$ if $[0,x)$ embeds in $[0,y)$. These classes are linearly
ordered, since the intervals are linearly ordered by inclusion.
By division with remainder, the interval below $xy$ is the ordered
sum of $y$ copies of the interval below $x$. This gives the same
multiplication on the classes in either model. By hypothesis $[a]<[a]^2$.
Also $[kx]=[x]$ for $x>\N$ and $0<k\in\N$ \cite[Theorem~6.4]{K}.

For $P=M,N$ and $i,n\in P$ with $n>0$, write
\[
  \lfloor a^{i/n}\rfloor_P=\max\{x\in P : P\models x^n\le a^i\}.
\]
\hypertarget{power-comparison}{We claim}
that for any standard rational numbers $0\le p<q\le1$,
\[
          [\lfloor a^p\rfloor_M]<[\lfloor a^q\rfloor_N].
\]
Write $p=i/n$ and $q=j/n$ with $i,j,n\in\N$. In either model $P$,
put $r=\lfloor a^{1/n}\rfloor_P$. Then $r>\N$ and
$r^n\le a<(r+1)^n$. Hence for $0<m\le n$,
\[
      r^m\le\lfloor a^{m/n}\rfloor_P<(r+1)^m\le 2^m r^m.
\]
Thus $[\lfloor a^{m/n}\rfloor_P]=[r]^m$ for $0\le m\le n$.
In particular $[r]^n=[a]$.
Put $c=[\lfloor a^{1/n}\rfloor_M]$, $d=[\lfloor a^{1/n}\rfloor_N]$
and $e=\max(c,d)$. Then $c^n=d^n=e^n=[a]$. Since $e\ge[1]$,
we have $e^{n-1}\le e^n$. If equality held, multiplying
$e^{n-1}=e^n$ by $e^k$ for $k=1,\ldots,n$ would give
\[
             [a]=e^n=e^{n+1}=\cdots=e^{2n}=[a]^2,
\]
contrary to $[a]<[a]^2$. Thus $e^{n-1}<[a]$.
If $d^j\le c^i$, we should have
\[
        [a]=d^n\le c^i d^{\,n-j}\le e^{n-1}<[a],
\]
which proves the \hyperlink{power-comparison}{claim}. The same holds with $M$ and $N$ interchanged.

Let $s$ code $S$ in $M$. We encode $S$ by the base~4 digits of an
exponent. In $M$ put
\[
 q_0=0,\qquad
 q_{i+1}=
 \begin{cases}
  4q_i+1&\text{if }(s)_i=0,\\
  4q_i+2&\text{otherwise}.
 \end{cases}
\]
Choose $h>\N$ in $M$ and put $b=\lfloor a^{q_h/4^h}\rfloor_M$.
Fix a standard $k\ge1$ and put $p=q_k/4^k$, $q=(q_k+1)/4^k$
and $\delta=1/4^{k+1}$.

The digit in position $k+1$ is either 1 or 2, so $4q_k+1\le q_{k+1}\le4q_k+2$.
To bound the contribution of the remaining digits, we prove by induction in $M$ that for $k+1\le t\le h$,
\[
     q_t=4^{t-k-1}q_{k+1}+r_t,\qquad 0\le r_t<4^{t-k-1}.
\]
For $t=k+1$ take $r_{k+1}=0$. If $t<h$, write
$q_{t+1}=4q_t+d$ with $d\in\{1,2\}$. Then we may take
$r_{t+1}=4r_t+d$, since
$4r_t+d<4(r_t+1)\le4^{t-k}$.
Dividing by $4^h$ and using the bounds on $q_{k+1}$, we obtain
\[
 p+\delta=\frac{4q_k+1}{4^{k+1}}
 \le\frac{q_{k+1}}{4^{k+1}}
 \le\frac{q_h}{4^h}
 <\frac{q_{k+1}+1}{4^{k+1}}
 \le\frac{4q_k+3}{4^{k+1}}=q-\delta.
\]
Applying the \hyperlink{power-comparison}{comparison of rational powers}
to $p<p+\delta$ and $q-\delta<q$, and using
$[x]<[y]\Rightarrow x<y$, we obtain
\[
 \lfloor a^p\rfloor_N<\lfloor a^{p+\delta}\rfloor_M
 \le b\le\lfloor a^{q-\delta}\rfloor_M<\lfloor a^q\rfloor_N.
\]
Thus $N\models a^{q_k}<b^{4^k}<a^{q_k+1}$. Define in $N$
\[
             Q(k)=\max\{j\le 4^k : a^j\le b^{4^k}\}.
\]
It follows that $Q(k)=q_k$ for every standard $k\ge1$.

Now fix $i\in\N$. Then
\[
 i\in S\quad\Longleftrightarrow\quad q_{i+1}\equiv 2\pmod 4
       \quad\Longleftrightarrow\quad N\models Q(i+1)\equiv 2\pmod 4.
\]
Since $Q$ is definable in $N$ using only the parameters $a,b$, we have $S\in\SSy(N)$.
The reverse inclusion follows by symmetry.
\end{proof}

\begin{proof}[Proof of Corollary~\ref{fried}, assuming Theorem~\ref{main}]
By \cite[Lemma~11.2]{K}, choose a countable nonstandard
$A\models\PA$ with $\emptyset'\notin\SSy(A)$. Take any $a>\N$ in $A$ and apply
Theorem~\ref{main}. Then $\emptyset'\notin\SSy(M)$. In every
nonstandard model of $\Th(\N)$ the formula defining the halting
problem has standard trace $\emptyset'$. Now apply Lemma~\ref{transfer}.
\end{proof}

For a completion $T$ of $\PA$ let $\Rep(T)$ be the family of sets
represented in $T$, i.e., sets of the form
$\{n\in\N : T\vdash\theta(\bar n)\}$, where $\theta(x)$ is a
formula of $\LA$ without parameters. Thus $\Rep(T)\subseteq\SSy(N)$
for every nonstandard $N\models T$.

\begin{corollary}\label{incomparable}
For any completions $T$ and $T'$ of $\PA$,
\[
      \mathcal C_T\subseteq\mathcal C_{T'}
       \quad\Longrightarrow\quad
      \Rep(T')\subseteq\Rep(T).
\]
There are $\con$ completions of $\PA$ 
whose classes of order-types are pairwise incomparable.
\end{corollary}

\begin{proof}
Let $K_T$ be the prime model of $T$. By Gaifman's theorem
\cite[Theorem~8.8]{K} take a countable proper conservative elementary
extension $A$ of $K_T$. Then $A$ is nonstandard and
$\SSy(A)=\Rep(T)$.
Apply Theorem~\ref{main} to $A$ and any $a>\N$ in $A$. We obtain
$M\models T$ such that, whenever $N\models T'$ and
$\ord N\cong\ord M$, Lemma~\ref{transfer} gives
\[
       \Rep(T')\subseteq\SSy(N)=\SSy(M)=\Rep(T).
\]
If $\mathcal C_T\subseteq\mathcal C_{T'}$, such an $N$ exists.
This proves the first assertion.

For $x\in 2^\N$ let $\mathcal X_x$ be the family of all sets
arithmetical in $x$. This is a countable Scott set.
By Odifreddi~\cite[Exercise~XIII.1.7(a)]{O}, there are $\con$ minimal
arithmetical degrees. Choose one real from each of these degrees.
The resulting set $P\subseteq 2^\N$ has cardinality $\con$, and its
members are pairwise arithmetically incomparable.
By Scott's theorem \cite{Sc} (see \cite[Theorem~1.5.3(3)]{KS}),
for each $x\in P$ choose a completion $T_x$ of $\PA$ with
$\Rep(T_x)=\mathcal X_x$. If $x,y\in P$ are
distinct, then $x\in\mathcal X_x\setminus\mathcal X_y$ and
$y\in\mathcal X_y\setminus\mathcal X_x$. The models constructed
above therefore witness both noninclusions.
\end{proof}

\section{Outline of the proof}\label{outline}

Fix a countable $A\models\PA$ and a nonstandard $a\in A$. We
explain how to obtain condition~\eqref{main:noembedding} of Theorem~\ref{main}. In
the model we construct, both $[0,a^2)^M$ and $[0,a)^M$ will have
power $\con$. We shall use the order of the generators of $M$ to
show that the first interval does not embed in the second.

To index the generators we shall construct a perfect tree
$T\subseteq 3^{<\N}$, where $3=\{0,1,2\}$. The finite sequences
in $T$ are its \emph{nodes}. The root is the empty sequence
$\varnothing$, and every initial segment of a node is again a node.
Each node $s$ has $k$ immediate successors, where $k=2$ or $3$.
They are obtained by appending $0,\ldots,k-1$ to $s$.

A \emph{path} through $T$ is an infinite sequence all of whose
finite initial segments belong to $T$. We order the set $B=[T]$
of paths lexicographically. A path $\eta$ passes through a node
$s$ if $s$ is an initial segment of $\eta$, written $s\subset\eta$.

We shall construct an elementary extension $U$ of $A$ generated
over $A$ by elements $b_\eta<a^2$ for $\eta\in B$, with
$b_\eta<b_\nu$ whenever $\eta<\nu$. We shall then choose
$J\subseteq B$ and take
\[
                  M=K(U;A\cup\{b_\eta : \eta\in J\}),
\]
where $K(U;Y)$ is the set of elements of $U$ definable over $Y$.
Since $\PA$ has definable Skolem functions, $A\prec M\prec U$.

% Common interval and a finite sample of the generators in path order.
\begin{center}
\begin{tikzpicture}[x=1pt,y=1pt,inner sep=1pt,font=\small,
    inc/.style={shorten <=1.2pt,shorten >=1.2pt,
      {Hooks[right,length=2.4pt,width=5pt]}-{Straight Barb[length=3pt,width=4pt]}},
    axis/.style={-{Stealth[length=4pt,width=4pt]},line width=.45pt}]
  % The three orders have the same elements below h.
  \node[font=\footnotesize] at (28,56.5) {Common interval};
  \draw[line width=1.1pt] (0,23) -- (53,23);
  \draw (0,20) -- (0,26) node[above=1pt] {$0$};
  \draw (53,20) -- (53,26) node[above=1pt] {$h$};
  \node at (28,6) {$h=\lfloor\log_2 a\rfloor>\N$};

  \draw[line width=.45pt] (53,23) -- (61,23);
  \draw[black!35,thin] (232,0) -- (232,46);
  \foreach \y in {0,23,46}{
    \draw[axis] (61,23) -- (75,\y) -- (248,\y);
    \draw (232,\y-2.5) -- (232,\y+2.5);
  }
  \node[anchor=base] at (232,53) {$a^2$};
  % Each pair gives a position and a flag for membership in J.
  \foreach \x/\chosen [count=\i] in {84/1,104/0,128/1,147/0,170/1,192/1,211/0}{
    \fill (\x,46) circle (1.85pt);
    \node[anchor=base] at (\x,53) {$b_{\eta_{\i}}$};
    \ifnum\chosen=1\relax
      \draw[black!65,densely dashed] (\x,25) -- (\x,44);
      \fill (\x,23) circle (1.85pt);
    \fi
  }

  \node (U) at (259,46) {\large $U$};
  \node (M) at (259,23) {\large $M$};
  \node (A) at (259,0) {\large $A$};
  \draw[inc] (A) -- (M);
  \draw[inc] (M) -- (U);
  \node[font=\footnotesize] at (309,56.5) {Generators over $A$};
  \node at (309,46) {$\{b_\eta : \eta\in B\}$};
  \node at (309,23) {$\{b_\eta : \eta\in J\}$};
  \node at (309,0) {$\varnothing$};
  \node[font=\footnotesize] at (169,-15)
    {Both inclusions are cofinal and elementary.};
\end{tikzpicture}
\end{center}

Our construction of $U$ is closely related to the proof of the first
Paris--Mills theorem~\cite{PM} (see also Kossak and Schmerl~\cite[Section~3.5]{KS}).
We impose additional conditions on the splitting of the generators
to control the distances between their proposed images.

Suppose that there is an order-embedding
\[
                 F:[0,a^2)^M\longrightarrow[0,a)^M.
\]
Fix $\eta\in J$. Since $F(b_\eta)\in M$, it is definable from
parameters in $A$ and finitely many of the generators used to form
$M$. Thus there are a function $f$ definable over $A$ and distinct
$\nu_1,\ldots,\nu_r\in J\setminus\{\eta\}$ such that
\[
                 F(b_\eta)=f(b_\eta,b_{\nu_1},\ldots,b_{\nu_r}).
\]
The
embedding $F$ need not be definable, and both $f$ and the tuple
$\bar b=(b_{\nu_1},\ldots,b_{\nu_r})$ may depend on $\eta$. 

We
first fix $f$ and $\bar b$ and ask which generators $x$ can satisfy $F(x)=f(x,\bar b)$.
Consider first two possible choices for $x$. Suppose that on some
interval of the domain the distance between any two images under
$F$ is at most $w$. If $x_1<x_2$ lie in this interval and the equation holds at
both points, then
\[
                 f(x_1,\bar b)<f(x_2,\bar b)\le f(x_1,\bar b)+w.
\]
Consequently, if we can choose $x_1<x_2$ such that
\[
       f(x_2,\bar b)\le f(x_1,\bar b)
       \quad\text{or}\quad f(x_2,\bar b)>f(x_1,\bar b)+w,
\]
we have excluded at least one of the two proposed images.
This comparison motivates the two-interval
alternative~\eqref{split:two} of Lemma~\ref{split}.

The three-interval alternative~\eqref{split:three} gives us
$x_1<x_2<x_3$ with
\[
                    |f(x_3,\bar b)-f(x_1,\bar b)|\le w'
\]
for a much smaller bound $w'$. Suppose that the equation holds
at both $x_1$ and $x_3$. Then for \emph{every} $x$ in $M$ between
these points we have
\[
                    f(x_1,\bar b)<F(x)<f(x_3,\bar b).
\]
Thus either one of the two outer values is already excluded, or
we may repeat the argument on the middle interval with $w'$ in
place of $w$. 

When we carry out the construction, the generators have yet to be chosen. We
therefore need whole intervals of choices for each $x_i$, with
enough choices left to deal with other functions later. This is
the content of the counting argument in Section~\ref{counting}.
Working in $A$, we keep a relation $R$ of possible simultaneous
choices $(x,z)$, where $z$ includes the auxiliary arguments.
Lemma~\ref{split} gives two or three disjoint intervals
$X_1<\cdots<X_k$ and a relation $R'$ of large relative size.
For each $(x_1,\ldots,x_k,z)\in R'$ we have $x_i\in X_i$ and
$(x_i,z)\in R$ for every $i$.

In Section~\ref{extension} we use these intervals to construct
$T$ and $U$. When we split a node of $T$, we assign the intervals
$X_1,\ldots,X_k$ to its $k$ immediate successors from left to right.
In case~\eqref{split:three} we split the middle successor
again for the same function and the same auxiliary arguments.
The estimates in the lemma ensure that these repetitions end
after a standard finite number of steps. By compactness we obtain
the generators $b_\eta$ in $U$ satisfying all the comparisons made
during the construction.

The extension is cofinal since, by elementarity, the bound in $A$
for any definable function on tuples below $a^2$ also applies to
its values on the generators.

At the same time we keep the standard system unchanged. Put
$h=\lfloor\log_2 a\rfloor$. For each definable $f$ we arrange
that $\min\{f(\bar b),h\}$ takes a value in $A$ on each tuple of
generators. Hence every element of $U$ below $h$ belongs to $A$.
Since $h$ is nonstandard, numbers below $h$ can code a nonstandard
number of bits. This gives $\SSy(U)=\SSy(A)$ and the same equality
for intermediate elementary submodels.

For each node $s\in T$, the paths through $s$ form the interval
\[
                  [s]=\{\eta\in B : s\subset\eta\}.
\]
Starting at $s$ and always taking the leftmost successor gives
the leftmost path $\lambda_s$ in $[s]$. Always taking the rightmost
successor gives the rightmost path $\rho_s$ in $[s]$. Put
\[
                  D=\{\lambda_s,\rho_s : s\in T\}.
\]
We require $D\subseteq J$. For a strictly increasing $g:D\to[0,a)^U$ put
\[
 Y_\eta=
 \bigcap_{\substack{\delta,\epsilon\in D\\\delta<\eta<\epsilon}}
                  (g(\delta),g(\epsilon))^U
                  \qquad(\eta\in B\setminus D).
\]
If $F(b_\delta)=g(\delta)$ for $\delta\in D$, then
$F(b_\eta)\in Y_\eta$ for every $\eta\in J\setminus D$. Thus we
can rule out all embeddings with this restriction $g$ by finding
just one $\eta\in J\setminus D$ for which $M\cap Y_\eta=\varnothing$.

Each node $s$ carries a bound $w_s$ on the distance between
proposed images. We keep a path $\eta$ if
\[
              g(\rho_s)-g(\lambda_s)\le w_s
              \qquad\text{for every }s\subset\eta.
\]
The root has bound $a$, and the leftmost and rightmost successors
of each node inherit its bound. Thus the paths we keep form a
nonempty perfect set $P$.

For each fixed $f$ and tuple $\bar b$ of generators of $U$,
Lemma~\ref{prune} shows that
\[
           \{\eta\in P\setminus D : f(b_\eta,\bar b)\in Y_\eta\}
\]
is nowhere dense in $P$. To see why, consider a split for $f$
with these auxiliary arguments. If the displayed set meets both
outer parts, then~\eqref{split:two} is impossible. In
case~\eqref{split:three} the two proposed images enclose the
images under $g$ of the endpoints of the middle part. The smaller
bound therefore holds there, and we can repeat the comparison.
As the repetitions end in a split of type~\eqref{split:two}, at
some step one of the outer parts must miss the displayed set.
We can start this argument in any nonempty open subset of $P$.

The tuple $\bar b$ may involve generators added long after $\eta$
enters $J$. In Section~\ref{choice} we therefore ask which finite
sets of additional indices suffice to define an element of $Y_\eta$
over $A$, $b_\eta$ and the generators indexed by $D$. Only finitely
many such sets are minimal. To see the key point, order three
minimal sets by the values they give in $Y_\eta$. An index used
only by the middle set could be replaced by a nearby member of $D$
while preserving both inequalities, contrary to minimality.

For each $g$, Proposition~\ref{avoid} uses Mycielski's theorem
to find $\con$ paths $\eta\in P\setminus D$ and pairwise disjoint
sets $H_\eta$ of at most two indices meeting every minimal set for
$\eta$. Thus if $\eta\in J$ and $J\cap H_\eta=\varnothing$, then
$M\cap Y_\eta=\varnothing$.

Since $D$ is countable and $U$ has power $\con$, we can list all
the maps $g$ in $\con$ steps. At each step we choose $\eta$ so
that $\{\eta\}\cup H_\eta$ avoids $D$ and all earlier choices.
This is possible since fewer than $\con$ indices have been used
and each rules out at most two choices. We put the chosen $\eta$
into $J$ and omit all of $H_\eta$. Any proposed embedding $F$
would give one of the maps on our list. At the corresponding step
we have arranged both $b_\eta\in M$ and $M\cap Y_\eta=\varnothing$,
leaving no possible value for $F(b_\eta)$.

Finally, $[0,a^2)^M$ contains the $\con$ distinct generators
chosen in this way. Since $U$ has power $\con$, so do $M$ and
$[0,a^2)^M$. By division with remainder, each element below $a^2$
is uniquely of the form $qa+r$ with $q,r<a$. Hence $[0,a)^M$
also has power $\con$.

\section{A counting lemma}\label{counting}

Put
\[
       I=a^{1/\N}=\{b\in A : A\models b^m<a
                                \text{ for every }m\in\N\}.
\]
This cut is closed under addition and multiplication. Also $h=\lfloor\log_2 a\rfloor$
belongs to $I\setminus\N$, since $h$ is nonstandard and
$h^m<2^h\le a$ for each standard $m$. Write $u\ll v$ if $iu<v$
for all $i\in I$, and $n>I$ if $n$ is greater than every element of $I$.

\begin{definition}
Let $n\in A$. A sequence $(x_i\mid i<n)$ of elements of $A$ is
\emph{$A$-finite} if there is a $c\in A$ such that $x_i=(c)_i$ for all $i<n$. We call $n$ its length
and say that $c$ codes the sequence of length $n$. A set $X\subseteq A$
is \emph{$A$-finite} if it is the range of such a sequence. We write
$|X|$ for the length of an $A$-finite enumeration of $X$ without
repetitions.
\end{definition}

$|X|$ is well defined by induction in $A$ on the length of initial
segments of enumerations.
A relation is $A$-finite
if the set of codes of its tuples is $A$-finite, and a function is
$A$-finite if its graph is $A$-finite. By a partition of $X$ into
$d$ parts we mean one given by an $A$-finite function
$p:X\longrightarrow[0,d)^A$. Its parts are
$X_i=\{x\in X : p(x)=i\}$ for $i<d$.

Every nonempty $A$-finite set has a greatest element. If $f$ is
definable in $A$ with parameters, its restriction to any $A$-finite
subset of its domain is $A$-finite
(see \cite[Proposition~4.2, Lemma~5.8 and Exercise~5.6]{K}).

\begin{definition}
Let $R\subseteq X$ be $A$-finite sets. We say that $R$ has
\emph{large relative size in $X$} if there is a positive $d\in I$
such that $|X|\le d|R|$.
\end{definition}

\begin{lemma}\label{sizes}
Suppose that $R$ has large relative size in $X$. If $R$ is
partitioned into $d$ parts, where $0<d\in I$, then some part
has large relative size in $X$.
\end{lemma}

\begin{proof}
Let $R_i$, $i<d$, be the parts. Choose $0<c\in I$ with $|X|\le c|R|$.
By induction in $A$, choose $j<d$ with $|R_j|$ maximal. Then
\[
             |X|\le c|R|=c\sum_{i<d}|R_i|\le cd|R_j|.
\]
Since $cd\in I$, the result follows.
\end{proof}

We now prove the two alternatives described in Section~\ref{outline}.
The idea is to choose one point from each of several successive
intervals, with a common auxiliary parameter. If no fixed pair of
intervals gives the first alternative often enough, we can discard
a few points and obtain a long increasing sequence of values in
a short interval. Three nearby terms then give the second alternative.
To bound the number of points we discard, we group the pairs in
a matching by dyadic intervals. Newman et al.~\cite{NRRS} use a
related argument to detect monotone patterns in arrays.

\begin{lemma}\label{split}
Let $X\subseteq[0,a^2)^A$ and $Z$ be nonempty $A$-finite sets.
Let $R\subseteq X\times Z$ be $A$-finite of large relative size
and let $f:X\times Z\longrightarrow A$ be an $A$-finite function. Suppose that
$1\le w\le a$, $n>I$ and $nw\ll |X|$.

There are $k=2$ or $3$ disjoint intervals $X_1<\cdots<X_k$ of $X$,
each of size at least $|X|/(2n)$, and a set $R'$ of large relative
size in $X_1\times\cdots\times X_k\times Z$ with the following
properties. For every $(x_1,\ldots,x_k,z)\in R'$ we have
$(x_i,z)\in R$ for each $i$. Writing $v_i=f(x_i,z)$, we have
\begin{enumerate}
\nameditem{$\mathrm{S}_2$}{split:two} if $k=2$, then $v_2\le v_1$ or $v_2>v_1+w$,
\nameditem{$\mathrm{S}_3$}{split:three} if $k=3$, then $|v_3-v_1|\le w'$ for a fixed $w'\ge1$
such that
\[
         nw'\ll |X_2|,\qquad \lfloor\sqrt n\rfloor w'\le w.
\]
\end{enumerate}
\end{lemma}

\begin{proof}
Since $h\in I$ and $R$ has large relative size, choose $d\in I$ with
\[
                 d\ge 2h+2,\qquad d|R|\ge 32|X||Z|.
\]
Put $w'=\lfloor dw/n\rfloor$. Divide $X$ into successive intervals
$B_1<\cdots<B_n$ whose sizes differ by at most one. Since
$2n<|X|$, we have
\[
              \frac{|X|}{2n}\le |B_i|\le\frac{2|X|}{n}.
\]
Write $\mathbb E$ for the average in $A$ over the coded tuples in
$\Omega=B_1\times\cdots\times B_n\times Z$. For
$u=(x_1,\ldots,x_n,z)\in\Omega$ put
\[
       S=S(u)=\{i : 1\le i\le n,\ (x_i,z)\in R\},
       \qquad v_i=f(x_i,z).
\]
For each $i$, every pair in $B_i\times Z$ occurs equally often
as $(x_i,z)$. Hence
\[
 \mathbb E|S|=\sum_{i=1}^n\frac{|R\cap(B_i\times Z)|}{|B_i||Z|}
       \ge\frac{n|R|}{2|X||Z|}\ge\frac{16n}{d}.
\]

For $i<j$ in $S$ call $(i,j)$ a \emph{bad pair} if $v_j\le v_i$
or $v_j>v_i+w$. Call $i<j<\ell$ in $S$ a \emph{good triple} if
\[
                  \ell-i\le d,\qquad v_i<v_\ell\le v_i+w'.
\]
Write $\mathbb P(E)=|E|/|\Omega|$ for each $A$-finite subset $E$
of $\Omega$. For $i<j$ and $i<j<\ell$, respectively, put
\[
\begin{aligned}
 E_{ij}&=\{u\in\Omega : (i,j)\text{ is a bad pair in }S(u)\},\\
 F_{ij\ell}&=\{u\in\Omega : (i,j,\ell)\text{ is a good triple in }S(u)\}.
\end{aligned}
\]
We claim that either
\[
       \mathbb P(E_{ij})\ge\frac{1}{d^4}
                  \qquad\text{for some }i<j,
\]
or
\[
       \mathbb P(F_{ij\ell})\ge\frac{1}{d^4}
                  \qquad\text{for some }i<j<\ell.
\]
Suppose otherwise. We shall show that, on average, we can remove at
most $3n/d$ indices from $S$ so that the remaining indices contain
neither a bad pair nor a good triple.

\smallskip\noindent
\emph{Removing bad pairs.}\enspace
For each $u\in\Omega$ form a maximal matching $\mathcal M=\mathcal M(u)$
of bad pairs in $S$. In $A$, go through the bad pairs in
lexicographic order, keeping a pair whenever neither index has
been used. Let $D_1$ be the set of endpoints of the pairs in
$\mathcal M$. The pairs are disjoint, so $|D_1|=2|\mathcal M|$.
A bad pair in $S\setminus D_1$ could be added to $\mathcal M$,
contrary to maximality. It remains to estimate $\mathbb E|\mathcal M|$.

Fix two $A$-finite sets of indices $L<J$. Let $e$ be the number of
bad pairs in $L\times J$ and $m$ the number of these pairs in
$\mathcal M$. List the latter as $(i_t,j_t)$, $1\le t\le m$, in
nondecreasing order of $v_{i_t}$. If $v_{j_t}\le v_{i_t}$, then
$(i_s,j_t)$ is bad for every $s\ge t$. If $v_{j_t}>v_{i_t}+w$,
then $(i_s,j_t)$ is bad for every $s\le t$. Since the $j_t$ are
distinct, we obtain
\[
 e\ge\sum_{t=1}^m\min\{t,m+1-t\}
   =\left\lfloor\frac{(m+1)^2}{4}\right\rfloor\ge\frac{m^2}{4}.
\]
By Cauchy--Schwarz and our assumption on the events $E_{ij}$,
\[
 (\mathbb E m)^2\le\mathbb E(m^2)\le 4\mathbb E e
 =4\sum_{i\in L,\,j\in J}\mathbb P(E_{ij})
 \le\frac{4|L||J|}{d^4}\le\frac{(|L|+|J|)^2}{d^4}.
\]

Since $n<|X|\le a^2<2^{2h+2}\le 2^d$, we can write each $i-1$,
$1\le i\le n$, as a binary string $s_i$ of length $d$, allowing
leading zeros. For each
binary string $\sigma$ in $A$ of length less than $d$, put
\[
\begin{aligned}
 L_\sigma&=\{i : s_i\text{ begins with }\sigma0\},\\
 J_\sigma&=\{i : s_i\text{ begins with }\sigma1\}.
\end{aligned}
\]
Let $m_\sigma$ count the pairs of $\mathcal M$ in
$L_\sigma\times J_\sigma$. Each pair $(i,j)\in\mathcal M$ is
counted exactly once, when $\sigma$ is the longest common initial
segment of $s_i$ and $s_j$. Since $L_\sigma<J_\sigma$ whenever
both sets are nonempty, the preceding estimate gives, for each
$p<d$,
\[
 \sum_{|\sigma|=p}\mathbb E m_\sigma
 \le\frac{1}{d^2}\sum_{|\sigma|=p}(|L_\sigma|+|J_\sigma|)
 =\frac{n}{d^2}.
\]
The last equality holds because each index occurs in exactly one
of these sets at level $p$. Summing over the $d$ levels, we get
\[
          \mathbb E|D_1|=2\mathbb E|\mathcal M|
             \le 2d\cdot\frac{n}{d^2}=\frac{2n}{d}.
\]

\smallskip\noindent
\emph{Removing good triples.}\enspace
Let $D_2$ be the set of first indices of all good triples.
Since a good triple $i<j<\ell$ satisfies $\ell-i\le d$, for each
$i$ there are at most $d$ choices for each of $j$ and $\ell$.
Hence
\[
 \mathbb E|D_2|
 \le\sum_{\substack{i<j<\ell\\ \ell-i\le d}}\mathbb P(F_{ij\ell})
 \le\frac{nd^2}{d^4}=\frac{n}{d^2}.
\]
Put $S'=S\setminus(D_1\cup D_2)$. Then $S'$ contains neither a
bad pair nor a good triple, and
\[
\begin{aligned}
 \mathbb E|S'|\ge\mathbb E|S|-\mathbb E|D_1|-\mathbb E|D_2|
 \ge\frac{16n}{d}-\frac{2n}{d}-\frac{n}{d^2}
 \ge\frac{13n}{d}.
\end{aligned}
\]

\smallskip\noindent
\emph{Deriving a contradiction.}\enspace
Choose $u\in\Omega$ such that
\[
       S'(u)=\{t_1<\cdots<t_r\},\qquad r\ge\frac{13n}{d}.
\]
Since there are no bad pairs in $S'(u)$, we have
\[
       v_{t_1}<v_{t_2}<\cdots<v_{t_r}
       \qquad\text{and}\qquad v_{t_r}-v_{t_1}\le w.
\]
For each $1\le p\le r-2$, the triple $(t_p,t_{p+1},t_{p+2})$
is not good. Hence either
\[
 t_{p+2}-t_p>d
 \qquad\text{or}\qquad
 v_{t_{p+2}}-v_{t_p}>\left\lfloor\frac{dw}{n}\right\rfloor.
\]
In either case,
\[
 w(t_{p+2}-t_p)+n(v_{t_{p+2}}-v_{t_p})>dw.
\]
On the other hand,
\[
\begin{aligned}
 \sum_{p=1}^{r-2}(t_{p+2}-t_p)
   &=t_r+t_{r-1}-t_1-t_2\le 2n,\\
 \sum_{p=1}^{r-2}(v_{t_{p+2}}-v_{t_p})
   &=v_{t_r}+v_{t_{r-1}}-v_{t_1}-v_{t_2}
   \le 2(v_{t_r}-v_{t_1})\le 2w.
\end{aligned}
\]
Summing the strict inequality over $p$ therefore gives
\[
                    (r-2)dw<2wn+2nw=4nw.
\]
Thus $r<4n/d+2$, contrary to $r\ge13n/d$, since $n>d$.
This proves the claim.

Fix an event $E$ of the form $E_{ij}$ or $F_{ij\ell}$ as in the
claim, and let $X_1<\cdots<X_k$ be the corresponding intervals.
Let $\pi:\Omega\to X_1\times\cdots\times X_k\times Z$ be the
coordinate projection and put $R'=\pi[E]$. Membership in $E$
depends only on the coordinates retained by $\pi$, so
$E=\pi^{-1}[R']$. Since all fibres of $\pi$ have the same size,
\[
             \frac{|R'|}{|X_1|\cdots|X_k||Z|}
             =\frac{|E|}{|\Omega|}=\mathbb P(E)\ge\frac{1}{d^4}.
\]
Thus $R'$ has large relative size since $d^4\in I$. By the
definition of $S$, each $(x_1,\ldots,x_k,z)\in R'$ satisfies
$(x_r,z)\in R$ for $1\le r\le k$.

A pair gives~\eqref{split:two}. For a triple $i<j<\ell$ we have
$w'\ge v_\ell-v_i\ge1$. Put $s=\lfloor\sqrt n\rfloor$.
Then $s>I$, since otherwise $n<(s+1)^2\in I$. Thus
$sw'\le sdw/n\le s^2w/n\le w$. For each $e\in I$, the facts
that $2ed\in I$ and $nw\ll |X|$ give
\[
          enw'\le edw<\frac{|X|}{2n}\le |B_j|=|X_2|.
\]
This proves $nw'\ll |X_2|$ and completes~\eqref{split:three}.
\end{proof}

\section{An elementary extension of \texorpdfstring{$A$}{A}}\label{extension}

We first construct a cofinal elementary extension $U$ of $A$ of
power $\con$ such that $[0,h)^U=[0,h)^A$, where
$h=\lfloor\log_2 a\rfloor$. The model $U$ will be generated over
$A$ by elements $b_\eta<a^2$ indexed in increasing order by the
paths through a perfect tree $T\subseteq 3^{<\N}$. 

For $N\models\PA$ and $Y\subseteq N$, write $K(N;Y)$ for the set
of elements definable in $N$ over $Y$. By \cite[Theorem~8.1]{K},
$K(N;Y)\prec N$. Throughout the construction a \emph{definable
function} is a total function definable with parameters in $A$.
We use the same letter for it in each elementary extension of $A$.
If $A\prec N$, every element of $K(N;A\cup Y)$ is of the form
$f(\bar b)$ for such a function $f$ and a tuple $\bar b$ from $Y$.

\subsection{Construction}
Enumerate the definable functions of positive arity as
$f_e(x,\bar y)$, $e\in\N$, with $f_0(x)=0$. Write $k_e$ for the
length of $\bar y$.

We build $T$ by a sequence of finite trees in $3^{<\N}$.
Write $L$ for the leaves of the current tree in lexicographic order.
Each node $s$ receives a nonempty $A$-finite set
$X_s\subseteq[0,a^2)^A$ of possible values and a bound $w_s\in A$
on the distance between proposed images. These assignments are
permanent and satisfy
\[
  1\le w_s\le a,\qquad w_s\ll |X_s|,\qquad
  X_s<X_t\quad\text{if }s<t\text{ in }L.
\]
We keep an $A$-finite relation $R\subseteq\prod_{s\in L}X_s$
of large relative size. Initially the root is the only
node and
\[
       R=X_\varnothing=[0,a^2)^A,\qquad w_\varnothing=a.
\]

We impose the following \hypertarget{compatibility}{compatibility condition}.
Whenever $(L,R)$ is replaced by $(L',R')$, we require that for
\emph{every} choice of a leaf $u_s\in L'$ extending each $s\in L$,
\[
    (x_u\mid u\in L')\in R'
       \quad\Longrightarrow\quad (x_{u_s}\mid s\in L)\in R.
\]

We first describe the basic module of the construction and then
explain how it is used at an arbitrary stage $m$.

\smallskip\noindent
\emph{Splitting a leaf.}\enspace
Fix $e$ and distinct leaves $s,t_1,\ldots,t_{k_e}$. Write
$\bar t=(t_1,\ldots,t_{k_e})$ and
$\bar x_{\bar t}=(x_{t_1},\ldots,x_{t_{k_e}})$.
Partition $R$ according to the value of
\[
                       \min\{f_e(x_s,\bar x_{\bar t}),h\}.
\]
This gives a coded partition into $h+1$ parts. Since $h+1\in I$,
Lemma~\ref{sizes} gives a part of large relative size in
$\prod_{t\in L}X_t$. Replace $R$ by this part.

Let $q$ be largest with $q^4w_s\le |X_s|$. Then $q>I$ since $w_s\ll |X_s|$. Put $n=q^2$, so $nw_s\ll|X_s|$.
Keep $n,e,\bar t$ fixed throughout the following splits.

Starting with $u=s$, regard the current relation as a subset of
$X_u\times Z$, where $Z=\prod_{t\in L\setminus\{u\}}X_t$. Apply Lemma~\ref{split} with
$w=w_u$ to the function
\[
                  (x,z)\longmapsto f_e(x,z_{t_1},\ldots,z_{t_{k_e}}).
\]
This function is $A$-finite on $X_u\times Z$ by definability.
Replace $u$ in $L$ by
its $k$ immediate successors $u_1<\cdots<u_k$, obtained by appending
$0,\ldots,k-1$, and put $X_{u_i}=X_i$. Use the relation $R'$ of
the lemma as the new relation. Since $(x_i,z)\in R$ for each $i$,
the new relation satisfies the \hyperlink{compatibility}{compatibility condition}.

The leftmost and rightmost successors inherit $w_u$. This is allowed since
$nw_u\ll |X_u|$ and each $|X_i|\ge |X_u|/(2n)$.
In case~\eqref{split:two} we stop. In case~\eqref{split:three}
give $u_2$ the bound $w'$ and repeat applying Lemma~\ref{split} at $u_2$, including the two
outer successors in the new product $Z$. Indeed,
\[
                     nw'\ll |X_{u_2}|,\qquad qw'\le w_u.
\]
Since $q>I$, some standard $r$ satisfies $q^r>a$.
After $r$ successive splits of type~\eqref{split:three} the
resulting middle successor $v$ would satisfy $q^r w_v\le w_s\le a$, although
$w_v\ge1$. Thus the operation ends after finitely many splits,
with a split of type~\eqref{split:two}.

\smallskip\noindent
\emph{Stage $m$.}\enspace
We form the following
three lists.

\smallskip\noindent
\emph{Step~1.}\enspace
At the start of the stage, list the leaves
$\sigma_1<\cdots<\sigma_r$.  For each $\sigma=\sigma_i$ in turn, complete Steps~2 and~3
before passing to the next leaf on the list.

\smallskip\noindent
\emph{Step~2.}\enspace
When we reach $\sigma$, list all pairs $(e,\bar t)$ with $e\le m$
and $\bar t=(t_1,\ldots,t_{k_e})$ an ordered tuple of distinct
current leaves, none of which extends $\sigma$. These may include
leaves created while processing $\sigma_1,\ldots,\sigma_{i-1}$.
Carry out Step~3 for each pair in turn.

\smallskip\noindent
\emph{Step~3.}\enspace
Fix a pair $(e,\bar t)$ from Step~2. List all current leaves $s$
with $\sigma\subseteq s$ as $s_1<\cdots<s_p$.
Perform one splitting operation at each $s_j$ in turn:
 
\emph{At $s_j$ restrict the current $R$ to fix the value of
$\min\{f_e(x_{s_j},\bar x_{\bar t}),h\}$ and choose $n$ as above.
Apply Lemma~\ref{split}, updating $L$ and $R$ after each split.
In case~\eqref{split:three} repeat at the middle successor with the
same $n,e,\bar t$. A split of type~\eqref{split:two} ends the
operation. If $j<p$, use the resulting $L$ and $R$ at $s_{j+1}$
and choose $n$ anew.}

The operation at $s_p$ completes this pair. For the next pair, list
all leaves now extending $\sigma$, including the new leaves.
After the last pair for $\sigma_i$, proceed to $\sigma_{i+1}$ on
the list from Step~1 if $i<r$. If $i=r$, the stage ends.

Each list is finite and each splitting operation terminates, so the
stage is finite. Since \(k_0=0\), the list in Step 2 is nonempty for every \(\sigma\), so every leaf present at the start of the stage splits at least once. Denote the tree, its leaves and the relation at the end of
stage $m$ by $T_m,L_m,R_m$.

\subsection{Verification}\label{verification}
Put $T=\bigcup_m T_m$ and $B=[T]$. Every node of $T$ has two or
three immediate successors, so $B$ is a nonempty compact perfect
space. We order $B$ lexicographically and write
$[s]=\{\eta\in B : s\subset\eta\}$. These sets form a clopen
basis.

We now use compactness to obtain the generators. Expand the
language of arithmetic by a constant $c_d$ for each $d\in A$
and a constant $b_\eta$ for each $\eta\in B$. Write
\[
  \mathcal L^*=\LA\cup\{c_d : d\in A\}\cup\{b_\eta : \eta\in B\}.
\]
For each $m\in\N$ choose a tuple $(x_s^m\mid s\in L_m)\in R_m$.
Let $s_m(\eta)$ be the unique leaf in $L_m$ on the path $\eta$.
Define an $\mathcal L^*$-expansion $A_m$ of $A$ by
\[
       c_d^{A_m}=d,\qquad b_\eta^{A_m}=x^m_{s_m(\eta)}.
\]
Thus two paths through the same leaf at stage $m$ give the same
element of $A_m$. The value of $b_\eta^{A_m}$ may vary with $m$.

With $\varphi$ ranging over all
$\mathcal L^*$-sentences, put
\[
  \Gamma=\{\varphi :
  (\exists m_0\in\N)(\forall m\ge m_0)\ A_m\models\varphi\}.
\]
Since each $A_m$ expands $A$ and interprets each $c_d$ as $d$,
the elementary diagram of $A$ is contained in $\Gamma$.

Since every finite subset of \(\Gamma\) holds in \(A_m\) for all sufficiently large \(m\), compactness gives a model $N^*\models\Gamma$. Let $N$ be its
reduct to $\LA$. Since $N^*$ satisfies the elementary diagram of
$A$, identify $d \in A$ with $c_d^{N^*}$ and write
$b_\eta$ for $b_\eta^{N^*}$.
Taking the Skolem hull of $A$ and the generators gives
\[
      U=K(N;A\cup\{b_\eta : \eta\in B\}),\qquad A\prec U\prec N.
\]

We verify that the generators satisfy the conditions imposed during
the construction. Fix any intermediate approximation $(L,R)$ and
choose $\eta_s\in[s]$ for each $s\in L$. At every later stage $m$
the leaf $s_m(\eta_s)$ extends $s$. Since $(x_t^m\mid t\in L_m)\in R_m$,
repeated application of the \hyperlink{compatibility}{compatibility condition} gives
\[
  (b_{\eta_s}^{A_m}\mid s\in L)
       =(x^m_{s_m(\eta_s)}\mid s\in L)\in R.
\]
Let $\rho_R$ be the formula over $A$ expressing membership in the
relation coded by $R$. The preceding display shows that
$\rho_R((b_{\eta_s})_{s\in L})\in\Gamma$.
Since $N^*\models\Gamma$, we have
$N\models\rho_R((b_{\eta_s})_{s\in L})$ when the constants are
interpreted as parameters. So $U\prec N$ gives
\[
               U\models\rho_R((b_{\eta_s})_{s\in L}).
\]
Thus, for every choice of paths through the corresponding leaves,
the generators in $U$ satisfy the disjunction in~\eqref{split:two}
at a split into two successors and the bound in~\eqref{split:three}
at a split into three.

In particular, $b_\eta<a^2$ and $b_\eta<b_\nu$ whenever $\eta<\nu$,
by considering a stage at which the two paths have separated.
Hence $\card(U)=\con$, since each element is definable over $A$
and finitely many generators. The range of any definable function
of arity $k$ on $([0,a^2)^A)^k$ is $A$-finite and hence bounded in $A$.
By elementarity the bound also holds on tuples of generators.
Thus $A\cfext U$.

For $\bar\nu=(\nu_1,\ldots,\nu_k)$ put
$\tup{\bar\nu}=(b_{\nu_1},\ldots,b_{\nu_k})$.
Fix $e$ and distinct paths $\eta,\nu_1,\ldots,\nu_{k_e}$.
Since the minimum length of a leaf tends to infinity, these paths
pass through distinct leaves at the start of every sufficiently
late stage $m\ge e$. Let $\sigma$ be the leaf on $\eta$ at the
start of such a stage. When we reach $\sigma$ in Step~2, the
current leaves $t_i$ on $\nu_i$ do not extend $\sigma$ and remain
fixed while we process $\sigma$. Thus Step~2 lists the pair
$(e,\bar t)$, and Step~3 for this pair starts a splitting operation
at the current leaf $s$ on $\eta$. Thus such \(s\) can be arbitrarily long. The restriction of $R$
before splitting $s$ fixes a value $c\in A$ such that
\[
          \min\{f_e(b_\xi,\tup{\bar\mu}),h\}=c
            \qquad(\xi\in[s],\ \mu_i\in[t_i]).
\]
Hence the truncated function is locally constant on tuples of
distinct paths.

For each formula $\varphi(x_1,\ldots,x_k)$ with parameters in $A$,
the set
\[
  E_\varphi=\{(\eta_1,\ldots,\eta_k)\in B^k :
               U\models\varphi(b_{\eta_1},\ldots,b_{\eta_k})\}
\]
is Borel in $B^k$. Indeed, the characteristic function of $\varphi$
is definable over $A$ and takes only the values $0$ and $1$.
Since $h>1$, truncation at $h$ leaves this function unchanged.
Thus the truth of $\varphi$ is locally constant on tuples of
pairwise distinct paths.
Partition $B^k$ into finitely many Borel sets according to which
coordinates are equal. On each part, after identifying the variables
corresponding to equal coordinates, the truth of $\varphi$ is locally
constant by the preceding argument. Hence $E_\varphi$ is Borel.

We next show that $[0,h)^U=[0,h)^A$. Let $u\in U$ with $u<h$.
Since $U$ is the Skolem hull of $A$ and the generators, we can write
$u=f(b_{\eta_1},\ldots,b_{\eta_k})$ with $f$ definable over $A$.
If no generators occur, then $u$ is definable over $A$ alone and
belongs to $A$ by elementarity. Otherwise, identify the variables of
$f$ corresponding to equal paths. The resulting function is definable
over $A$, so it occurs in our enumeration as some $f_e$. Thus $u=f_e(b_{\xi_1},\ldots,b_{\xi_r})$
where $\xi_1,\ldots,\xi_r$ are pairwise distinct and $k_e=r-1$.
At a sufficiently late stage, Step~3 processed $e$ at a leaf on
$\xi_1$ with auxiliary leaves on $\xi_2,\ldots,\xi_r$. Before
splitting, we restricted $R$ to a single part of the partition by
the truncated value of $f_e$. Its index $c$ lies in $[0,h]^A$.
Since the generators satisfy this restriction in $U$, we have
\[
 c=\min\{f_e(b_{\xi_1},\ldots,b_{\xi_r}),h\}
   =\min\{u,h\}=u.
\]
Thus $u\in A$, as required.
Since $h>\N$ and $A\prec U$, the \hypertarget{standard-systems}{overspill argument}
(see \cite{K}) gives $\SSy(U)=\SSy(A)$.

For each $s\in T$ let $\lambda_s$ and $\rho_s$ be the leftmost
and rightmost paths in $[s]$, respectively. Then
$D=\{\lambda_s,\rho_s : s\in T\}$ is a countable dense subset
of $B$. Fix a strictly increasing map
$g:D\longrightarrow[0,a)^U$. For $\eta\in B\setminus D$ put
\[
           Y_\eta=\bigcap_{\substack{\delta,\epsilon\in D\\
                         \delta<\eta<\epsilon}}
                         (g(\delta),g(\epsilon))^U.
\]
An order-embedding sending $b_\delta$ to $g(\delta)$ for
$\delta\in D$ must send $b_\eta$ into $Y_\eta$ whenever it is
defined at $b_\eta$.

\begin{lemma}\label{prune}
There is a nonempty perfect $P\subseteq B$ such that for every
definable $f(x,\bar y)$ and every fixed tuple $\bar\nu$ of paths
in $B$, the set
\[
 \{\eta\in P\setminus D :
          f(b_\eta,\tup{\bar\nu})\in Y_\eta\}
\]
is nowhere dense in $P$.
\end{lemma}

\begin{proof}
For $s\in T$ put $\Delta_s=g(\rho_s)-g(\lambda_s)$ and let
\[
       P=\{\eta\in B : \Delta_s\le w_s
                         \text{ for every }s\subset\eta\}.
\]
This set is closed. The root satisfies the inequality since
$w_\varnothing=a$. At each node the leftmost and rightmost successors
inherit its bound, and $\Delta_s$ cannot increase under extension.
Thus we can always continue along either outer successor. In
particular, $P$ is nonempty and perfect.

Fix $f$ and $\bar\nu$, and denote the set in the statement by $H$.
We may assume that the
$\nu_i$ are distinct and $f=f_e$. Suppose $H$ is dense in some
nonempty relatively open subset $V$ of $P$. Choose $\xi\in V$
distinct from the $\nu_i$. By the choice of stages, the construction
performed the operation for $e$ at some $s\subset\xi$ with
$\varnothing\ne P\cap[s]\subseteq V$ and auxiliary leaves $t_i\subset\nu_i$.

We follow the successive splits of this operation, starting at
$u=s$. We shall show that whenever the operation splits a node $u$
with $P\cap[u]\ne\varnothing$, the node $u$ has three successors
and $P$ contains a path through the middle one.

Let $u_1<\cdots<u_k$ be the immediate successors of such a node $u$.
For $i\in\{1,k\}$ we have
\[
             \Delta_{u_i}\le\Delta_u\le w_u=w_{u_i}.
\]
Indeed, $[u_i]\subseteq[u]$, and the two outer successors inherit
the bound of $u$. Thus $P\cap[u_1]$ and
$P\cap[u_k]$ are nonempty relatively open subsets of $V$. By the density of $H$ in
$V$, choose
\[
          \eta\in H\cap[u_1],\qquad \eta'\in H\cap[u_k].
\]
Put
\[
       y=f_e(b_\eta,\tup{\bar\nu}),\qquad
       y'=f_e(b_{\eta'},\tup{\bar\nu}).
\]
Since $\eta,\eta'\notin D$, neither path is an endpoint, so
\[
       \lambda_u<\eta<\rho_{u_1}<\lambda_{u_k}<\eta'<\rho_u.
\]
We have $y\in Y_\eta$ and $y'\in Y_{\eta'}$ by the definition of
$H$. Applying the definition of these two sets to the indicated
endpoints and using the strict increase of $g$, we obtain
\[
     g(\lambda_u)<y<g(\rho_{u_1})<g(\lambda_{u_k})<y'<g(\rho_u).
\]
In particular,
\[
            0<y'-y<g(\rho_u)-g(\lambda_u)=\Delta_u\le w_u.
\]

Consider the leaves immediately after the split at $u$. Use the
paths $\eta,\eta'$ through $u_1,u_k$, respectively, and for each
$i$ use the fixed path $\nu_i$ through $t_i$. Choose an arbitrary
path through each remaining leaf.
As proved above, the corresponding generators satisfy the comparison
imposed at this split. In the notation of Lemma~\ref{split}, we have
$v_1=y$ and $v_k=y'$.

If $k=2$, condition~\eqref{split:two} gives $y'\le y$ or $y'>y+w_u$.
Both alternatives contradict $0<y'-y<w_u$.

Thus $k=3$. In this case the construction assigns the bound $w'$
to the middle successor $u_2$, and~\eqref{split:three} gives
\[
                     y'-y=|v_3-v_1|\le w'=w_{u_2}.
\]
Since $\eta\in[u_1]$ and $\eta'\in[u_3]$, we have
\[
              \eta<\lambda_{u_2}<\rho_{u_2}<\eta'.
\]
Using $y\in Y_\eta$ and $y'\in Y_{\eta'}$ once more, we obtain
\[
              y<g(\lambda_{u_2})<g(\rho_{u_2})<y'.
\]
Consequently,
\[
       \Delta_{u_2}=g(\rho_{u_2})-g(\lambda_{u_2})
                    <y'-y\le w_{u_2}.
\]
Every proper initial segment of $u_2$ already satisfies the
inequality defining $P$, since it lies on any path in $P\cap[u]$.
We have just verified the inequality at $u_2$ itself. By always
taking the leftmost successor after $u_2$, we obtain
$\lambda_{u_2}\in P\cap[u_2]$.

The next split in this operation is at $u_2$, with the same
$n,e,\bar t$. Since $\varnothing\ne P\cap[u_2]\subseteq V$, we can
repeat the argument there, keeping the auxiliary paths $\nu_i$
fixed and choosing a new pair of paths from $H$. It follows by
induction that every split in this operation has
type~\eqref{split:three}.
This contradicts the fact that the operation must end with a split
of type~\eqref{split:two}. 
Thus $H$ is nowhere dense in $P$.
\end{proof}

\section{Choosing an elementary submodel}\label{choice}

For $J\subseteq B$ put
\[
                   M_J=K(U;A\cup\{b_\eta : \eta\in J\}).
\]
Wang~\cite{W} uses a similar family of
Skolem hulls indexed by subsets of $2^\N$ to obtain models with
different standard systems.

We shall choose $J$ containing $D$. Given $g$ as in the preceding
section, we want some $\eta\in J\setminus D$ for which
$M_J\cap Y_\eta=\varnothing$.

\begin{lemma}[Mycielski {\cite{My}, see \cite[Theorem~19.1]{Ke}}]\label{myc}
Let $X$ be a nonempty perfect Polish space and let $E_n$ be meager
in $X^n$ for each $n\ge1$. There is a Cantor set $Q\subseteq X$
such that for every $n\ge1$ no tuple of $n$ distinct points of $Q$
belongs to $E_n$.
\end{lemma}

\begin{proposition}\label{avoid}
Fix $g$ and let $P$ be as in Lemma~\ref{prune}. There are a Cantor
set $Q\subseteq P\setminus D$ and pairwise disjoint sets
$H_\eta\subseteq B\setminus\{\eta\}$, $\eta\in Q$, each with at
most two elements, such that for every $J\subseteq B$,
\[
           J\cap H_\eta=\varnothing
       \quad\Longrightarrow\quad
           M_{J\cup\{\eta\}}\cap Y_\eta=\varnothing.
\]
\end{proposition}

\begin{proof}
Fix $\eta\in P\setminus D$. Call a finite set
$F\subseteq B\setminus(D\cup\{\eta\})$ a \emph{minimal support}
if it is minimal under inclusion subject to
\[
                  M_{D\cup\{\eta\}\cup F}\cap Y_\eta\ne\varnothing.
\]
Let $\mathcal F_\eta$ be the family of minimal supports and put
$K_\eta=\bigcup\mathcal F_\eta$. For each $F\in\mathcal F_\eta$
choose a witness $y_F$ in the displayed intersection.
\hypertarget{support-inclusion}{We claim} that for $F_1,F_2,F_3\in\mathcal F_\eta$,
\[
    y_{F_1}\le y_{F_2}\le y_{F_3}
       \quad\Longrightarrow\quad F_2\subseteq F_1\cup F_3.
\]
Indeed, suppose $\xi\in F_2\setminus(F_1\cup F_3)$. Write each
$y_{F_i}$ as a definable function of generators indexed by
$D\cup\{\eta\}\cup F_i$. Only the middle expression uses $b_\xi$.
By local constancy in Section~\ref{verification}, replacing $b_\xi$
by $b_\delta$ for some sufficiently close $\delta\in D$ preserves
both inequalities. Here we identify repeated paths and choose
$\delta$ distinct from the other finitely many paths used.
By convexity the new value still belongs to $Y_\eta$, contradicting
the minimality of $F_2$.

If $\mathcal F_\eta\ne\varnothing$, fix $F_0\in\mathcal F_\eta$.
On the supports with $y_F\ge y_{F_0}$ the map $F\mapsto F\cap F_0$
is injective. Indeed, if
$y_{F_0}\le y_F\le y_{F'}$ and $F\cap F_0=F'\cap F_0$, then
the \hyperlink{support-inclusion}{claim} gives $F\subseteq F_0\cup F'$, whence
$F\subseteq F'$ and so $F=F'$ by minimality. The same argument
applies below $y_{F_0}$. Since $F_0$ is finite, so are
$\mathcal F_\eta$ and $K_\eta$.

Put $X=P\setminus D$. This is a dense $G_\delta$ subset of $P$
and hence a nonempty perfect Polish space. To see that $\xi\in K_\eta$
is analytic, list $F$ in increasing order as $\bar\nu$. A witness exists just when
$f(b_\eta,\tup{\bar\nu},\tup{\bar\delta})\in Y_\eta$ for some
definable $f$ and some finite tuple $\bar\delta$ from $D$.
For each of these countably many choices, membership in $Y_\eta$
amounts to countably many Borel comparisons by
Section~\ref{verification}, since each $g(\delta)$ is definable
over $A$ and finitely many generators. Testing also the proper
subsets of $F$ shows that $F\in\mathcal F_\eta$ is Borel. Now
project the relation $\xi\in F\in\mathcal F_\eta$.

For $r\ge0$ let $E_{r+1}$ consist of the tuples
$(\eta,\nu_1,\ldots,\nu_r)\in X^{r+1}$ such that
\[
         F\subseteq\bigcup_{i=1}^r K_{\nu_i}
               \quad\text{for some }F\in\mathcal F_\eta.
\]
For $r=0$ the union is empty. The relation is analytic, since
for each length of $F$ the inclusion requires only finitely many
tests of membership in the $K_{\nu_i}$. Fix $\nu_1,\ldots,\nu_r$ and put
$L=\bigcup_{i=1}^r K_{\nu_i}$. The section in the first coordinate
is contained in
\[
     \{\eta\in X : M_{D\cup L\cup\{\eta\}}\cap Y_\eta
                                   \ne\varnothing\}.
\]
Since $D\cup L$ is countable, this is a countable union of sets
nowhere dense in $X$ by Lemma~\ref{prune}. Thus $E_{r+1}$ is
meager by the Kuratowski--Ulam theorem.

Take $Q$ as in Lemma~\ref{myc}. For each $\eta\in Q$ the set
\[
                K_\eta\setminus
                    \bigcup_{\nu\in Q\setminus\{\eta\}}K_\nu
\]
meets every $F\in\mathcal F_\eta$. Otherwise, by finiteness of $F$,
some distinct $\nu_1,\ldots,\nu_r\in Q\setminus\{\eta\}$ would
cover $F$ by their sets $K_{\nu_i}$, contrary to the choice of $Q$.

Choose an inclusion-minimal subset $H_\eta$ of the displayed set
meeting every member of $\mathcal F_\eta$. The sets $H_\eta$ are
pairwise disjoint.
For each $\xi\in H_\eta$ some $F\in\mathcal F_\eta$
satisfies $F\cap H_\eta=\{\xi\}$, since otherwise we could
remove $\xi$. If $H_\eta$ contained three distinct elements,
we could order the corresponding supports by their witnesses.
The middle support would then contain an element of $H_\eta$
absent from both others, contradicting the
\hyperlink{support-inclusion}{inclusion proved above}.
Thus $\card(H_\eta)\le2$.

Finally, if $M_{J\cup\{\eta\}}\cap Y_\eta\ne\varnothing$, then
$M_{D\cup\{\eta\}\cup F}\cap Y_\eta\ne\varnothing$ for some finite
$F\subseteq J\setminus(D\cup\{\eta\})$. Taking $F$ minimal gives $F\in\mathcal F_\eta$,
so $J\cap H_\eta\ne\varnothing$.
\end{proof}

\begin{proof}[Proof of Theorem~\ref{main}]
Since $\card(U)=\con$ and $D$ is countable, we can list all strictly
increasing maps from $D$ into $[0,a)^U$ as
$(g_\alpha\mid\alpha<\con)$, allowing repetitions. Such maps exist
since $[0,a)^A$ contains a copy of $\mathbb Q$.

At stage $\alpha<\con$ apply Proposition~\ref{avoid} to $g_\alpha$.
Choose $\eta_\alpha\in Q$ with $H_\alpha=H_{\eta_\alpha}$ so that
\[
     (\{\eta_\alpha\}\cup H_\alpha)\cap
       \left(D\cup\bigcup_{\beta<\alpha}
                       (\{\eta_\beta\}\cup H_\beta)\right)=\varnothing.
\]
Indeed, the set to be avoided has cardinality less than $\con$.
Each of its elements rules out at most two of the $\con$ choices,
once as the chosen path and once as a member of one of the
pairwise disjoint sets.

Put $J=D\cup\{\eta_\alpha : \alpha<\con\}$ and $M=M_J$.
Then $A\prec M\prec U$, $A\cfext M$ and $\card(M)=\con$,
giving~\eqref{main:cf}. Since $\SSy(A)\subseteq\SSy(M)\subseteq\SSy(U)$,
the \hyperlink{standard-systems}{equality $\SSy(U)=\SSy(A)$}
gives~\eqref{main:ssy}.

Suppose $F$ embeds $[0,a^2)^M$ in $[0,a)^M$. Choose $\alpha$ with
$F(b_\delta)=g_\alpha(\delta)$ for all $\delta\in D$. Then
$F(b_{\eta_\alpha})\in M\cap Y_{\eta_\alpha}$, where $Y_{\eta_\alpha}$
is defined using $g_\alpha$. But $J\cap H_\alpha=\varnothing$,
contrary to Proposition~\ref{avoid}. This proves~\eqref{main:noembedding}.
\end{proof}

Recall that $M$ is \emph{resplendent} if, for every finite tuple
$\bar c$ from $M$, every sentence in a finite expansion of the
language of $(M,\bar c)$ that is consistent with $\Th(M,\bar c)$
holds in some expansion of $(M,\bar c)$.
Bovykin and Kaye~\cite[Question~2]{BK} asked whether, for every
uncountable resplendent model $M\models\PA$ and every completion
$T$ of $\PA$, the order of $M$ can be expanded to a model of $T$.
They proved this when $T$ is coded in $M$ \cite[\S9]{BK}.
Thus any counterexample for $T=\Th(\N)$ must satisfy
$\Th(\N)\notin\SSy(M)$.

In a resplendent model $M\models\PA$, any two infinite closed
bounded intervals are order-isomorphic
\cite[Lemma~17]{B}. Thus for any $a,b>\N$,
\[
    [0,a)^M=[0,a-1]^M\cong[0,b-1]^M=[0,b)^M.
\]
Taking $b=a^2$ shows that condition~\eqref{main:noembedding}
of Theorem~\ref{main} fails in every resplendent model of $\PA$.
Our proof of Corollary~\ref{fried} relies on~\eqref{main:noembedding}
and therefore leaves the following question unanswered.

\begin{question}
Is there an uncountable resplendent model $M\models\PA$ such that
\[
        (M,{<})\not\cong(N,{<})\qquad
        \text{for every }N\models\Th(\N)?
\]
\end{question}

Consider again the family $(T_x)_{x\in P}$ of completions in the
proof of Corollary~\ref{incomparable}. For each $x\in P$, that
proof gives a model $M_x\models T_x$ satisfying~\eqref{main:noembedding}
with $\SSy(M_x)=\mathcal X_x$.
If $y\in P$ and $N\models T_y$ has the same order-type as $M_x$,
then Lemma~\ref{transfer} gives
\[
  \mathcal X_y=\Rep(T_y)\subseteq\SSy(N)=\SSy(M_x)=\mathcal X_x.
\]
Since the sets $\mathcal X_x$ are pairwise incomparable under
inclusion, $y=x$. Thus the order of $M_x$ determines its complete
theory within this family of $\con$ completions. Our argument
does not rule out a model of the same order-type for some other
completion $T$ with $\Rep(T)\subseteq\mathcal X_x$. This leaves
the following question open.

\begin{question}[Shelah {\cite[Question~1.4]{Sh}}]
Is there a nonstandard model $M\models\PA$ such that for every
$N\models\PA$,
\[
           (M,{<})\cong(N,{<})\quad\Longrightarrow\quad M\equiv N?
\]
\end{question}

\subsection*{Declaration of AI use}
The author obtained Lemma~\ref{transfer} with the assistance of
OpenAI's GPT-6.2. The author used OpenAI's GPT-6.3 to obtain a
proof of the main result (Theorem~\ref{main}) and a
first draft. The author has verified
the present version without the use of AI and takes full
responsibility for the final presentation.

\enlargethispage{1.5\baselineskip}


\begin{thebibliography}{99}
\setlength{\baselineskip}{9.5pt}
\bibitem{B} A. I. Bovykin, \emph{On order-types of models of arithmetic},
Ph.D. thesis, University of Birmingham, 2000.
\bibitem{BK} A. Bovykin and R. Kaye, \emph{Order-types of models of
Peano arithmetic}, in \emph{Logic and Algebra} (Y. Zhang, ed.),
Contemp. Math., vol.~302, Amer. Math. Soc., Providence, RI, 2002,
pp.~275--285. \doilink{10.1090/conm/302/05055}.
\bibitem{F} H. Friedman, \emph{One hundred and two problems in mathematical
logic}, J. Symbolic Logic \textbf{40} (1975), no.~2, 113--129. \doilink{10.2307/2271891}.
\bibitem{GL} L. Galeotti and B. L\"owe, \emph{Order types of models of
fragments of Peano arithmetic}, Bull. Symbolic Logic \textbf{28} (2022),
no.~2, 182--206. \doilink{10.1017/bsl.2021.48}.
\bibitem{H} L. Henkin, \emph{Completeness in the theory of types},
J. Symbolic Logic \textbf{15} (1950), no.~2, 81--91. \doilink{10.2307/2266967}.
\bibitem{K} R. Kaye, \emph{Models of Peano Arithmetic}, Oxford Logic
Guides, vol.~15, Clarendon Press, Oxford, 1991. \doilink{10.1093/oso/9780198532132.001.0001}.
\bibitem{Ke} A. S. Kechris, \emph{Classical Descriptive Set Theory},
Graduate Texts in Mathematics, vol.~156, Springer-Verlag, New York, 1995. \doilink{10.1007/978-1-4612-4190-4}.
\bibitem{KS} R. Kossak and J. H. Schmerl, \emph{The Structure of Models
of Peano Arithmetic}, Oxford Logic Guides, vol.~50, Clarendon Press,
Oxford, 2006.\newline \doilink{10.1093/acprof:oso/9780198568278.001.0001}.
\bibitem{My} J. Mycielski, \emph{Independent sets in topological algebras},
Fund. Math. \textbf{55} (1964), no.~2, 139--147. \doilink{10.4064/fm-55-2-139-147}.
\bibitem{NRRS} I. Newman, Y. Rabinovich, D. Rajendraprasad and C. Sohler,
\emph{Testing for forbidden order patterns in an array},
Random Structures Algorithms \textbf{55} (2019), no.~2, 402--426.\newline
\doilink{10.1002/rsa.20840}.
\bibitem{O} P. G. Odifreddi, \emph{Classical Recursion Theory}, Vol.~II,
Studies in Logic and the Foundations of Mathematics, vol.~143,
North-Holland, Amsterdam, 1999.
\href{https://shop.elsevier.com/books/classical-recursion-theory-volume-ii/odifreddi/978-0-444-50205-6}{ISBN~978-0-444-50205-6}.
\bibitem{PM} J. Paris and G. Mills, \emph{Closure properties of countable
non-standard integers}, Fund. Math. \textbf{103} (1979), no.~3,
205--215. \doilink{10.4064/fm-103-3-205-215}.
\bibitem{P} K. Potthoff, \emph{\"Uber Nichtstandardmodelle der Arithmetik
und der rationalen Zahlen}, Z. Math. Logik Grundlagen Math. \textbf{15}
(1969), 223--236. \doilink{10.1002/malq.19690151304}.
\bibitem{Sc} D. Scott, \emph{Algebras of sets binumerable in complete
extensions of arithmetic}, in \emph{Recursive Function Theory},
Proc. Sympos. Pure Math., vol.~5, Amer. Math. Soc., Providence, RI,
1962, pp.~117--121. \doilink{10.1090/pspum/005/0141595}.
\bibitem{Sh} S. Shelah, \emph{Models of $\PA$: when two elements are necessarily
order automorphic}, Math. Log. Q. \textbf{61} (2015), no.~6, 399--417. \doilink{10.1002/malq.200920124}.
\bibitem{W} W. Wang, \emph{On non-standard models of arithmetic with
uncountable standard systems}, preprint, 2020.
\href{https://arxiv.org/abs/2007.05885}{\nolinkurl{arXiv:2007.05885}}.
\end{thebibliography}
\end{document}